\documentclass[11pt]{article}

\usepackage[letterpaper, margin=1in]{geometry}
\usepackage{enumitem}
\usepackage{mathtools}
\usepackage{amsthm}
\usepackage{amssymb}
\usepackage{mathrsfs}
\usepackage{xspace}
\usepackage{bm}
\usepackage[breakable]{tcolorbox}
\usepackage{longtable}
\usepackage{booktabs}
\usepackage{graphicx}
\usepackage{relsize}
\usepackage{tikz}
  \usetikzlibrary{positioning,fit,calc}
  \tikzstyle{block} = [draw=black, ultra thin, text width=2cm, minimum height=1.3cm, font = {\footnotesize\itshape},align=center]  
  \tikzstyle{arrow} = [thick,->,>=stealth]

  \usepackage[page,toc,titletoc,title]{appendix}
\usepackage[textsize=footnotesize]{todonotes}
\usetikzlibrary{shapes,arrows,positioning,patterns}
\usepackage{comment}
\usepackage{hyperref}
\usepackage{cleveref}
\hypersetup{
    colorlinks=true,
    citecolor=blue,
    linkcolor=blue,
    filecolor=blue,      
    urlcolor=blue,
}
\usepackage{thm-restate}
\usepackage{placeins}
\usepackage{needspace}
\usepackage[font=small,labelfont=bf,margin=0.06in]{caption}

\usepackage[style=alphabetic,maxnames=999]{biblatex}
\AtEveryBibitem{
  \clearfield{editor}
  \clearlist{editor}
  \clearname{editor}
  \clearfield{location}
  \clearlist{location}
  \clearname{location}
  \clearfield{isbn}
  \clearlist{isbn}
  \clearname{isbn}
  \ifentrytype{online}
    {}
    {\clearfield{url}}
}

\RequirePackage[osf,sc]{mathpazo}
\usepackage{microtype}
\usepackage{framed}
\usepackage{mdframed}
\usepackage{float}
\usepackage{xcolor}

\newcommand{\ind}[2][]{%
  \mathrel{
    \mathop{
      \vcenter{
        \hbox{\oalign{\noalign{\kern-.3ex}\hfil$\vert$\hfil\cr
              \noalign{\kern-.7ex}
              $\smile$\cr\noalign{\kern-.3ex}}}
      }
    }^{#2}\displaylimits_{#1}
  }
}

\newlength{\leftbarwidth}
\newlength{\leftbarsep}
\renewenvironment{leftbar}[1][blue]
{%
\def\FrameCommand
{%
{\hspace{-8pt} \color{#1} \vrule width 3pt}%
\hspace{0pt}
\fboxsep=\FrameSep\colorbox{#1!5!}%
}%
\MakeFramed{\hsize\hsize\advance\hsize-\width\FrameRestore}%
}
{\endMakeFramed}
\makeatletter

  \if@todonotes@disabled 
  \excludecomment{szin}
  \else 
  
  \fi

  \if@todonotes@disabled
  \excludecomment{janin}
  \else
  
  \fi

  \if@todonotes@disabled 
  \excludecomment{new}
  \else 
  
  \fi

\makeatother

\newcommand\myitem[1]{\hyperref[item:#1]{\emph{\ref*{item:#1}.}{}}\xspace}

\newtheorem{theorem}{Theorem}[section]

\newtheorem*{theorem*}{Theorem}
\newtheorem{theorem?}[theorem]{?`Theorem?}

\newtheorem{corollary}[theorem]{Corollary}
\newtheorem*{corollary*}{Corollary}
\newtheorem{lemma}[theorem]{Lemma}
\newtheorem*{lemma*}{Lemma}
\newtheorem{lemma?}[theorem]{?`Lemma?}

\newtheorem*{proposition*}{Proposition}

\newtheorem*{wrong*}{False Statement}

\crefname{theorem?}{Theorem{\scriptsize{?}}}{Theorems{\scriptsize{?}}}
\crefname{lemma?}{Lemma{\scriptsize{?}}}{Lemmas{\scriptsize{?}}}
\crefname{Theorem?}{Theorem{\scriptsize{?}}}{Theorems{\scriptsize{?}}}
\crefname{Lemma?}{Lemma{\scriptsize{?}}}{Lemmas{\scriptsize{?}}}

\newtheorem{claim}{Claim}[section]

\crefname{claim}{claim}{Claims} 
\Crefname{claim}{Claim}{Claims} 

\newenvironment{claimproof}[1][\proofname]{%
  \begin{proof}[#1]%
}{%
  \end{proof}%
}

\theoremstyle{remark}
\newtheorem{remark}[theorem]{Remark}

\newtheorem{definition}[theorem]{Definition}

\newcommand{\from}{\colon}

\def\phi{\varphi}

\def\N{\mathbb N}

\def\epsilon{\varepsilon}
\def\eps{\varepsilon}

\renewcommand{\setminus}{-}
\renewcommand{\le}{\leqslant}
\renewcommand{\leq}{\le}
\renewcommand{\ge}{\geqslant}
\renewcommand{\geq}{\ge}

\newcommand{\CC}{\mathscr C}
\newcommand{\DD}{\mathscr D}

\newcommand{\funding}{JD and SzT received funding from the European Research Council (ERC) with grant agreement No.\ 101126229 -- {\sc BUKA}.
NM received funding from the European Union through an ERA Fellowship with grant agreement No.\ 101334340 -- {\sc LoCoMoDe}.\\[0.5em]
\hspace*{\fill}\includegraphics[width=40px]{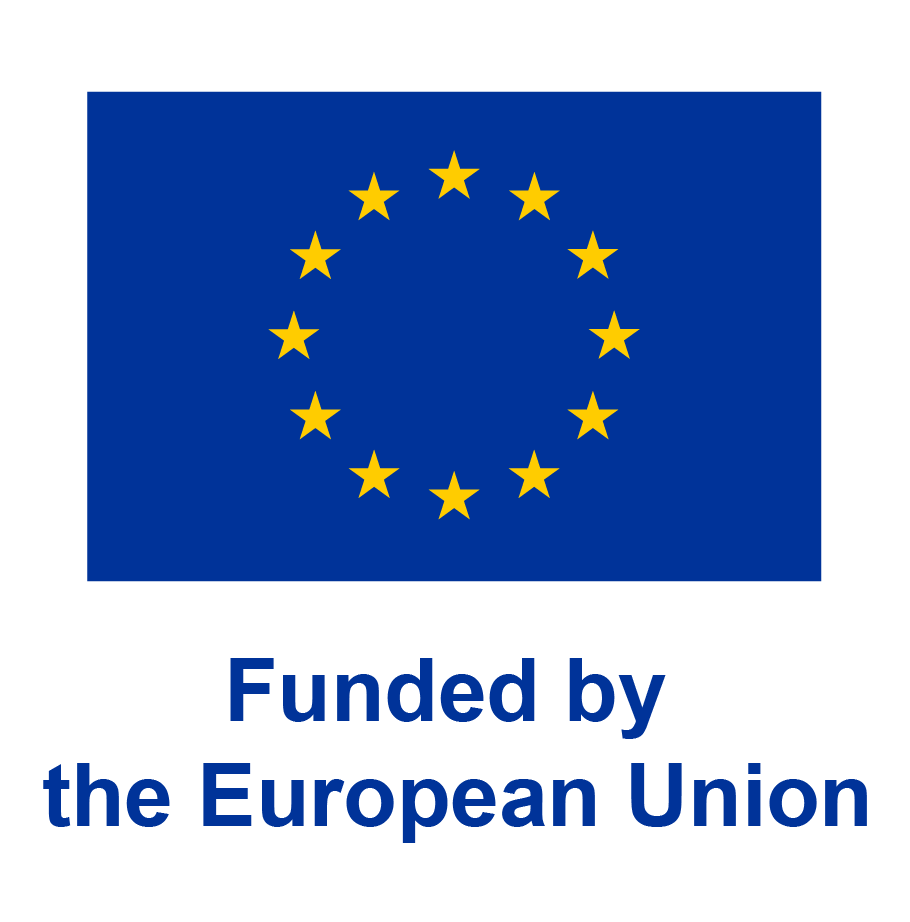}\hspace{1em}\includegraphics[width=40px]{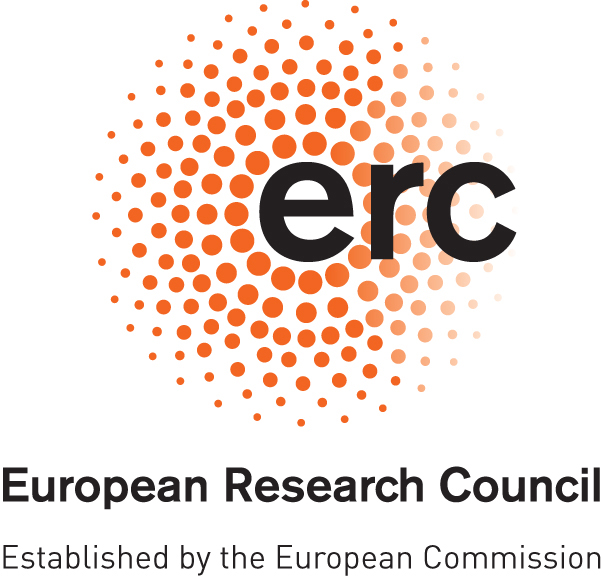}
}

\title{Almost linear neighborhood complexity\\in monadically dependent classes, via UDTFS\footnote{\funding}
}
\author{Julien Duron, Nikolas M\"ahlmann, Szymon Toru{\'n}czyk}
\date{}

\begin{document}
\maketitle

\begin{abstract}
We give a short proof of the fact that monadically dependent graph classes have almost linear neighborhood complexity, reproving the result of Dreier, M\"ahlmann, McCarty, Pilipczuk, and Toru\'nczyk (SODA 2027). Our proof uses the property of uniform definability of types over finite sets (UDTFS) from model theory.
\end{abstract}

\paragraph{AI disclosure.} 
The presented proof was obtained in November 2025, without using AI tools.
We used GPT-6 Astra and Claude Opus 5.5 to help write the document, based on our draft. 

\section{Introduction}

The goal of this note is to reprove the following result (see \Cref{sec:prelims} for definitions), where $N^G(v)$ denotes the neighborhood of the vertex $v$ in the graph $G$.
\begin{restatable}[{\cite[Theorem~2]{DreierMMPT26}}]{theorem}{neighborhoodcomplexity}\label{thm:neighborhood-complexity}
Every monadically dependent graph class $\CC$ has almost linear neighborhood complexity: for  every $\varepsilon>0$ there is a constant $c=c(\CC,\varepsilon)$ such that for every $G\in\CC$ and every non-empty set $A\subseteq V(G)$,
\[
    \left|\{N^G(v)\cap A:v\in V(G)\}\right|\leq c |A|^{1+\varepsilon}.
\]
\end{restatable}
Stated differently, \Cref{thm:neighborhood-complexity} says that the set system of neighborhoods in a graph from a fixed monadically dependent graph class $\CC$ has a \emph{shatter function} whose growth is almost linear. More generally, the same applies to the set system 
$\{\phi(A,v):v\in V(G)\}$ defined by any fixed first-order formula $\phi(x,y)$, where $\phi(A,v)=\{a\in A:G\models \phi(a,v)\}$. 
In this case, the constant $c$ depends on $\CC$, $\phi$, and $\eps$.
This follows by an easy reduction to \Cref{thm:neighborhood-complexity}, or directly from its proof.

\Cref{thm:neighborhood-complexity} was first proved in~\cite{DreierMMPT26} using a reduction to the weakly sparse case
(that is, the case of monadically dependent classes of $K_{t,t}$-free graphs for some fixed $t$), using induction on the VC-dimension.
Here we give a quicker reduction to the weakly sparse case which uses 
\emph{uniform definability of types over finite sets}, a property from model theory which applies in the context of  dependent theories, and more generally, relations of bounded VC-dimension \cite{EshelKaplan2021}. 
This property allows to encode, for any vertex $v$, the neighborhood $N_G(v)\cap A$ of $v$ in $A$, using a tuple of elements of $A$ of fixed length.
We select encoding tuples coordinate by coordinate using a sampling lemma from \cite{DreierEMMPT24}, and then apply the reduction to weakly sparse classes from~\cite{DreierMMPT26}.

\Cref{thm:neighborhood-complexity} is the starting point of the recent algorithmic results for monadically dependent classes of graphs, which show that they have almost bounded merge-width~\cite{DreierMPT26} and admit fixed-parameter tractable first-order model checking~\cite{DreierMT26}. The proof presented here is simpler than the original one, but uses a non-trivial black-box result, and may be of independent interest.

\section{Preliminaries}\label{sec:prelims}

We write $\N$ for the set of non-negative integers. All graphs considered here are finite, undirected, and simple. For a graph $G$ and a vertex $v\in V(G)$, we denote by $N^G(v)$ the set of neighbors of $v$ in $G$.

\paragraph{Transductions and monadic dependence.}
We view graphs as relational structures in the signature with one (symmetric, irreflexive) binary relation $E$.
For $k\in\N$, a \emph{$k$-colored graph} is a graph equipped with $k$ unary predicates $U_1,\ldots,U_k$.
A \emph{$k$-coloring} $G^+$ of a graph $G$ assigns interpretations of these predicates on $V(G)$; the predicates need not be disjoint.
A \emph{coloring} of $G$ is a $k$-coloring for some $k\in\N$.

\begin{definition}\label{def:transduction}
A \emph{first-order transduction} $T$ is specified by $k\in\N$ and a first-order formula $\theta(x,y)$ in the signature of $k$-colored graphs. For a graph $G$, the set $T(G)$ consists of all graphs obtainable as follows: choose a $k$-coloring $G^+$ of $G$, form the graph $\theta(G^+)$ with vertex set $V(G)$ in which distinct vertices $u,v$ are adjacent if and only if $G^+\models\theta(u,v)\vee\theta(v,u)$, and take an induced subgraph.
\end{definition}

For a graph class $\CC$, write $T(\CC)\coloneqq\bigcup_{G\in\CC}T(G)$. We say that $\CC$ \emph{transduces} a graph class $\DD$ if $\DD\subseteq T(\CC)$ for some first-order transduction $T$. These definitions extend to classes of structures over a common signature: replace $G$ by a structure $M$ and allow $\theta$ to use its signature together with the added unary predicates.

Monadic dependence originates in the work of Baldwin and Shelah~\cite{BaldwinShelah1985} and Shelah~\cite{Shelah1986}. We use the following formulation in terms of transductions.\footnote{In the original model-theoretic definition, a theory $T$ is monadically NIP if every expansion of every model of $T$ by unary predicates is NIP. For a class $\CC$ of relational structures, this is applied to the theory of $\CC$, the set of sentences true in every member of $\CC$. Its equivalence with \Cref{def:monadic-dependence} is nontrivial, and uses the hereditary-class result of Braunfeld and Laskowski~\cite[Proposition~4.9]{BraunfeldLaskowski2026}; see also Przybyszewski~\cite[Section~2.6.2, Theorem~2.57]{Przybyszewski2026}.}

\begin{definition}\label{def:monadic-dependence}
A class $\CC$ of graphs, or more generally of structures over a common signature, is \emph{monadically dependent} (or \emph{monadically NIP}) if it does not transduce the class of all finite graphs. Otherwise, it is \emph{monadically independent}.
\end{definition}

Transductions compose, so if $\CC$ is monadically dependent, then $T(\CC)$ and all its subclasses are monadically dependent.

\needspace{8\baselineskip} 
\paragraph{Neighborhood complexity.}
\begin{definition}\label{def:neighborhood-complexity}
The \emph{neighborhood complexity} of a graph $G$ is the function $\pi_G\from\N\to\N$ defined by:
\[
    \pi_G(k) \coloneqq
    \max_{\substack{S\subseteq V(G)\\|S|\le k}}
    \left|\{N^G(v)\cap S:v\in V(G)\}\right|,
\]
which counts the maximum number of distinct neighborhoods of vertices in $G$ restricted to a set of size at most~$k$.

A graph class $\CC$ has \emph{almost linear neighborhood complexity} if
$\pi_G(k)\le k^{1+o(1)}$ for all $G\in\CC$.
More precisely: for every $\varepsilon>0$ there is some constant $c=c(\CC,\varepsilon)$ such that $\pi_G(k)\leq c k^{1+\varepsilon}$ for every $G\in\CC$ and every integer $k\geq 1$.
\end{definition}

\paragraph{The weakly sparse case.}
A graph class is \emph{weakly sparse} if, for some $t\geq 1$, none of its members contains $K_{t,t}$ as a subgraph. Every weakly sparse monadically dependent graph class is nowhere dense; this follows by combining~\cite{AdlerAdler2014,Dvorak2018}. We do not need the definition of nowhere denseness here, only the following theorem.

\begin{theorem}[{\cite{EickmeyerGKKPRS17}}]\label{thm:nowhere-dense-neighborhood-complexity}
Every nowhere dense graph class has almost linear neighborhood complexity.
\end{theorem}

\begin{corollary}\label{cor:weakly-sparse-neighborhood-complexity}
Every weakly sparse monadically dependent graph class has almost linear neighborhood complexity. 
\end{corollary}

\paragraph{Uniform definability of types over finite sets.}
Let $\CC$ be a class of structures over a common signature $\sigma$, and let $\varphi(x,y)$ be a first-order $\sigma$-formula, where $x$ and $y$ are single variables.

\begin{definition}\label{def:udtfs}
The formula $\varphi(x,y)$ has \emph{uniform definability of types over finite sets (UDTFS)} over $\CC$ if there are $k\in\N$ and a first-order $\sigma$-formula $\psi(y,z_1,\ldots,z_k)$ such that for every structure $M\in\CC$, every finite $A\subseteq M$ with $|A|\geq 2$, and every $v\in M$, there are $a_1,\ldots,a_k\in A$ satisfying
\[
    M\models\varphi(v,a)\ \Longleftrightarrow\ M \models \psi(a,a_1,\ldots,a_k)
    \qquad\text{for every }a\in A.
\]
Thus for every element $v$ (that is possibly outside $A$), $\psi(y,z_1,\ldots,z_k)$ defines the $\varphi$-type of $v$ over $A$ using only parameters from $A$.
The number $k$ and the formula $\psi$ depend only on $\varphi$ and $\CC$, and the parameters $a_i$ need not be distinct.
\end{definition}

Equivalently, one may require this for every finite non-empty $A$ and allow a fixed finite family of defining formulas, choosing one of them together with the parameters. The qualification $|A|\geq 2$ in the single-formula version allows this finite choice to be encoded by equality patterns among additional parameters from $A$.

\paragraph{VC-dimension and UDTFS.}
For $M\in\CC$, a finite set $A\subseteq M$ is \emph{shattered by $\varphi$} if for every $B\subseteq A$ there is $v\in M$ such that
\[
    M\models\varphi(v,a)\quad\Longleftrightarrow\quad a\in B
    \qquad\text{for every }a\in A.
\]
We say that $\varphi$ has \emph{VC-dimension at most $d$ on $\CC$} if every set shattered by $\varphi$ in any $M\in\CC$ has size at most $d$. It has \emph{bounded VC-dimension on $\CC$} if such a $d\in\N$ exists.

\begin{theorem}[Eshel--Kaplan~{\cite[Theorem~14]{EshelKaplan2021}}]\label{thm:vc-udtfs}
Let $\CC$ be a class of structures over a common signature $\sigma$, and let $\varphi(x,y)$ be a first-order $\sigma$-formula. If $\varphi$ has bounded VC-dimension on $\CC$, then $\varphi$ has UDTFS over $\CC$.
\end{theorem}

\begin{remark}
    \cite[Theorem~14]{EshelKaplan2021} is stated in model-theoretic terms for arbitrary models of (possibly incomplete) theories in which $\varphi$ has bounded VC-dimension. 
    Applied to the theory of $\CC$, this gives the formulation in terms of classes of structures that we use above. 
    Earlier works already established UDTFS in the monster model of a complete theory that is \emph{dp-minimal}~\cite{Guingona2012} or, more generally, \emph{dependent} (NIP)~\cite{chernikov2015externally}.
    As monadic dependence implies dp-minimality, we could have also used these results for our paper.
    We refrained from doing so, because porting from the setting of complete theories to the setting of classes of structures would require extra work.
\end{remark}

We also use the following consequence of the characterization of monadic dependence by Baldwin and Shelah.

\begin{theorem}[{\cite[Theorem~8.1.8]{BaldwinShelah1985}}]\label{thm:monadic-vc}
Let $\CC$ be a monadically dependent class of structures over a common signature $\sigma$. Every first-order $\sigma$-formula $\varphi(x,y)$ has bounded VC-dimension on $\CC$, with a bound depending only on $\CC$ and $\varphi$.
\end{theorem}

\paragraph{Sampling.}
We use the following sampling lemma from~\cite{DreierEMMPT24}, also used in~\cite{DreierMMPT26}. For $n\geq 2$, put $\lambda(n)\coloneqq 150\ln n$.

\begin{lemma}[{\cite[Lemma~10]{DreierEMMPT24}}]\label{lem:sampling}
Let $H=(A,B,E)$ be a bipartite graph with $|A|\geq 2$ and no isolated vertices in $B$. Then there are subsets $A'\subseteq A$ and $B'\subseteq B$ such that
\[
    |B'|\geq \frac{|B|}{\lambda(|A|)}
\]
and every vertex of $B'$ has exactly one neighbor in $A'$.
\end{lemma}

\section{Proof of the neighborhood complexity theorem}\label{sec:proof}

Fix a monadically dependent graph class $\CC$. By \Cref{thm:monadic-vc,thm:vc-udtfs}, the adjacency formula $E(x,y)$ has UDTFS over $\CC$. Fix a witnessing formula $\psi(y,z_1,\ldots,z_k)$.
For $G\in\CC$, $A\subseteq V(G)$ with $|A|\geq 2$, and $b\in V(G)$, call a tuple $\bar a=(a_1,\ldots,a_k)\in A^k$ an \emph{encoding of $b$ over $A$} if
\[
    \psi(A;\bar a)\coloneqq\{a\in A:G\models\psi(a,\bar a)\}
    =N^G(b)\cap A.
\]
Every vertex has an encoding by the choice of $\psi$.
In the expansion naming $A$ by $U_A$, the formula
\[
    \operatorname{Enc}(x,z_1,\ldots,z_k)\coloneqq
    \bigwedge_{j=1}^k U_A(z_j)\ \land
    \forall y\bigl(U_A(y)\to(E(x,y)\leftrightarrow\psi(y,z_1,\ldots,z_k))\bigr)
\]
expresses that $(z_1,\ldots,z_k)$ is an encoding of $x$ over $A$.

\subsection{Definable encodings}

\begin{lemma}\label{lem:definable-encodings}
There are first-order formulas $\alpha_1(x,z),\ldots,\alpha_k(x,z)$, depending only on $\psi$ and $k$, with the following property. Let $G\in\CC$ and $A,B\subseteq V(G)$ with $|A|\geq 2$. After naming $A$ by a unary predicate $U_A$, there are $k$ additional unary predicates $U_1,\ldots,U_k$, interpreted as subsets of $A$, and a set $B'\subseteq B$ with
\[
    |B'|\geq\frac{|B|}{\lambda(|A|)^k}\ ,
\]
such that the formulas $\alpha_i$ define functions $f_i:B'\to A$ and $(f_1(b),\ldots,f_k(b))$ is an encoding of $b$ over $A$ for every $b\in B'$.
More precisely, $\alpha_i$ uses only $E,U_A,U_1,\ldots,U_i$, and in the resulting expansion $G^+$,
\[
    G^+\models\alpha_i(b,a)\quad\Longleftrightarrow\quad a=f_i(b)
    \qquad \text{for all $b\in B'$ and $a\in V(G)$}.
\]
\end{lemma}

\begin{proof}
By induction on $i \in \{0,1,\ldots,k\}$,
we will define formulas $\alpha_1(x,z),\ldots,\alpha_i(x,z)$ and maintain the following invariant: after naming $A$ by $U_A$ and suitably interpreting $U_1,\ldots,U_{i}$ as subsets of~$A$, there is a set $B_{i}\subseteq B$ with
\[
    |B_{i}|\geq\frac{|B|}{\lambda(|A|)^{i}}\ ,
\]
such that the functions $f_1,\ldots,f_{i}$ defined by
\[
    G^+\models\alpha_j(b,a)\quad\Longleftrightarrow\quad a=f_j(b)
    \qquad
    \text{for all\: $b\in B_{i}$,\: $a\in V(G)$,\: $1\leq j \leq i$}
\]
are well-defined and $(f_1(b),\ldots,f_{i}(b))$ extends to an encoding of $b$ over $A$ for every $b\in B_{i}$.

For $i=0$, the invariant holds with $B_0=B$, since every vertex has an encoding. For the induction step, assume that $i\ge 1$ and $\alpha_1,\ldots,\alpha_{i-1}$ have been defined and the invariant holds for $i-1$. 
Consider the auxiliary formula
\begin{align*}
    \beta_i(x,z)&\coloneqq
    \exists z_1\cdots\exists z_k\left(
        \operatorname{Enc}(x,z_1,\ldots,z_k)\land (z_i=z)
        \land\bigwedge_{j<i}\alpha_j(x,z_j)\right).
\end{align*}
For $i=1$, the conjunction over $j<i$ is empty: $\beta_1(x,z)$ says that $x$ has an encoding whose first coordinate is $z$. In general, $\beta_i(x,z)$ says that the previously selected coordinates can be extended to an encoding whose $i$-th coordinate is $z$. 


Towards defining $\alpha_i$ and $B_i$,
consider the bipartite graph with parts $A$ and $B_{i-1}$, using disjoint copies if these sets overlap, in which $a\in A$ is adjacent to $b\in B_{i-1}$ precisely when $\beta_i(b,a)$ holds. The extension invariant ensures that no vertex of $B_{i-1}$ is isolated. By \Cref{lem:sampling}, there are $A_i\subseteq A$ and $B_i\subseteq B_{i-1}$ such that
\[
    |B_i|\geq\frac{|B_{i-1}|}{\lambda(|A|)}
    \geq\frac{|B|}{\lambda(|A|)^i}\ ,
\]
and every $b\in B_i$ has a unique neighbor in $A_i$. Interpret $U_i$ as $A_i$. Then
\[
    \alpha_i(x,z) \coloneqq U_i(z) \wedge \beta_i(x,z)
\]
defines this unique neighbor as $f_i(b)$ for each $b\in B_i$. Keep the restrictions of the earlier functions to $B_i$.
By the definition of $\beta_i$, the tuple $(f_1(b),\ldots,f_i(b))$ extends to an encoding, so the invariant is preserved. 

After $k$ steps, take $B'=B_k$. The full tuple $(f_1(b),\ldots,f_k(b))$ is an encoding for every $b\in B'$. 
\end{proof}

\subsection{Reduction to the weakly sparse case}

We finish with the reduction from~\cite{DreierMMPT26}, keeping track of the multiplicity caused by forgetting the order of the encoding coordinates.

\neighborhoodcomplexity*

\begin{proof}[Proof of \Cref{thm:neighborhood-complexity}]
Fix $\varepsilon>0$, $G\in\CC$, and a set $A\subseteq V(G)$. Put $n=|A|$. If $n\leq 1$, there are at most two neighborhoods in $A$, so assume $n\geq 2$.
Choose $B\subseteq V(G)\setminus A$ containing exactly one representative of each distinct neighborhood in $A$ realized outside $A$. We will prove that $|B|\le |A|^{1+o(1)}$, which implies the theorem,
since the vertices of $A$ contribute at most $|A|$ further neighborhoods.


Apply \Cref{lem:definable-encodings} to obtain $B'\subseteq B$ and definable functions $f_1,\ldots,f_k:B'\to A$ with
\begin{align}\label{eq:bound-B-prime}
        |B'|\geq\frac{|B|}{\lambda(n)^k}.
\end{align}
Define the bipartite graph $H$ with parts $A$ and $B'$ and
\[
    N^H(b)=\{f_1(b),\ldots,f_k(b)\}\qquad \text{for all $b\in B'$}.
\]
To prove the theorem, it remains to prove the following two claims, which relate the size of $B$ to the number of different neighborhoods in $H$, and bound the latter.

\noindent
\begin{minipage}[t]{.5\linewidth}
\begin{claim}\label{claim:bound-B}
    $|B| \leq n^{o(1)}\cdot{}\left|\{N^H(b):b\in B'\}\right|$.
\end{claim}
\end{minipage}%
\begin{minipage}[t]{.5\linewidth}
\begin{claim}\label{claim:bound-nbds-H}
    $\left|\{N^H(b):b\in B'\}\right| \leq n^{1+o(1)}$.
\end{claim}
\end{minipage}
\par\vspace{\topsep}

In both statements, the $o(1)$ terms denote anonymous (possibly different) functions of $n$ that converge to $0$ as $n$ goes to infinity and that only depend on $\CC$.

\begin{claimproof}[Proof of \Cref{claim:bound-B}]
Distinct vertices of $B'$ have distinct ordered tuples $(f_1(b),\ldots,f_k(b))$: a common tuple would encode the same neighborhood in $A$. For any neighborhood $S=N^H(b)$, at most $|S|^k\leq k^k$ distinct tuples can have $S$ as their set of entries. Consequently,
\begin{align}\label{eq:bound-B-prime-2}
    |B'|\leq k^k\left|\{N^H(b):b\in B'\}\right|.
\end{align}
Combining \eqref{eq:bound-B-prime} and \eqref{eq:bound-B-prime-2} gives
\[
    {|B|}
    \leq \lambda(n)^k\cdot |B'|
    \leq (k \lambda(n))^k\cdot \left|\{N^H(b):b\in B'\}\right|.
\]
Since $k$ depends only on $\CC$, we have $(k\lambda(n))^{k}\leq n^{o(1)}$, which proves the claim.
\end{claimproof}

\begin{claimproof}[Proof of \Cref{claim:bound-nbds-H}]
As $|A|=n$ and $N^H(b)\subseteq A$ for all $b\in B'$, it is sufficient to show that $H$ is contained in a graph class $\DD$ that depends only on $\CC$ and has almost linear neighborhood complexity.

The graph $H$ is obtained from $G$ by a fixed first-order transduction $T$: besides $U_A,U_1,\ldots,U_k$ from \Cref{lem:definable-encodings}, use a predicate $R$ naming $B'$, define edges using
\[
    \theta(x,y)\coloneqq
    R(x)\land\neg U_A(x)\land U_A(y)\land\bigvee_{i=1}^k\alpha_i(x,y),
\]
symmetrize, and take the induced subgraph on $A\cup B'$. The transduction $T$ is fixed independently of $G,A,B$, since the formulas $\alpha_i$ are fixed.

Since each vertex on the $B'$ side has degree at most $k$ in $H$, the graph $H$ is $K_{k+1,k+1}$-free.
Let $\DD$ be the subclass of $T(\CC)$ that contains all its $K_{k+1,k+1}$-free graphs. In particular $\DD$ contains~$H$. 
By definition, $\DD$ is weakly sparse. As monadic dependence is preserved by transductions and taking subclasses, $\DD$ is still monadically dependent.
By \Cref{cor:weakly-sparse-neighborhood-complexity}, $\DD$ has almost linear neighborhood complexity.
\end{claimproof}

Combining \Cref{claim:bound-B,claim:bound-nbds-H} yields
$
    |B|\leq n^{o(1)}\cdot n^{1+o(1)}\leq n^{1+o(1)}
$,
as required.
\end{proof}

\printbibliography

\end{document}